\documentclass[dvipsnames,letterpaper,11pt]{article}
\usepackage[margin=1in]{geometry}
\usepackage{microtype}
\usepackage{booktabs}
\usepackage{multirow}
\usepackage{amsmath,amssymb,amsthm}
\usepackage{mathtools}
\usepackage{calc}
\usepackage{xcolor}
\usepackage{xspace}
\newtheorem{theorem}{Theorem}
\newtheorem{lemma}{Lemma}

\usepackage[square,numbers,sort&compress,longnamesfirst]{natbib}
\usepackage[hidelinks]{hyperref}
\usepackage[nameinlink,noabbrev]{cleveref}
\usepackage{doi}
\Crefformat{equation}{(#2#1#3)}
\labelcrefformat{equation}{(#2#1#3)}
\Crefrangeformat{equation}{(#3#1#4)--(#5#2#6)}
\Crefrangeformat{equation}{(#3#1#4)--(#5#2#6)}
\Crefmultiformat{equation}{(#2#1#3)}{ and~(#2#1#3)}{, (#2#1#3)}%
  {, and~(#2#1#3)}
\Crefmultiformat{equation}{(#2#1#3)}{ and~(#2#1#3)}{, (#2#1#3)}%
  {, and~(#2#1#3)}

\newcommand{\ie}{i.e.,\xspace}

\newcommand{\E}{\mathbb{E}}
\newcommand{\PP}{\mathbb{P}}
\newcommand{\caw}{c}
\newcommand{\WW}{\mathrm{WW}}
\newcommand{\WM}{\mathrm{WM}}
\newcommand{\MW}{\mathrm{MW}}
\newcommand{\MM}{\mathrm{MM}}
\newcommand{\hh}{1}
\newcommand{\OO}{\mathcal O}
\newcommand{\SSS}{\mathcal S}
\newcommand{\dd}{\,\mathrm d}

\title{Faster Symmetric Rendezvous II: Asymptotics}
\author{
  Javier Cembrano\thanks{Department of Industrial Engineering, Universidad de Chile, Santiago, Chile. \href{mailto:javiercembrano@dii.uchile.cl}{javiercembrano@dii.uchile.cl}.}
  \and Felix Fischer\thanks{School of Mathematical Sciences, Queen Mary University of London, UK. \href{mailto:felix.fischer@qmul.ac.uk}{felix.fischer@qmul.ac.uk}.}		
  \and Max Klimm\thanks{Institute for Mathematics, Technische Universität Berlin, Germany and Department of Economics, Sciences Po, Paris, France. \href{mailto:klimm@tu-berlin.de}{klimm@tu-berlin.de}.}}

\date{}

\begin{document}

\maketitle

\begin{abstract}
In the symmetric rendezvous problem on discrete locations, two players follow the same randomized strategy to visit one of~$n$ locations in each time step $t=0,1,\dots$ with the goal of meeting as quickly as possible in the same location. A canonical strategy, due to Anderson and Weber (\textit{J.~Appl.~Probab.}, 1990), proceeds in rounds of $n-1$ steps; a player either waits in a dedicated home location for the entire round or tours the remaining $n-1$ locations in a uniform random order; the decision to wait or tour is made independently for each round with a fixed probability. As~$n$ grows, the expected meeting time of this strategy with the optimal waiting probability is $\caw n + o(n)$ for $\caw\approx 0.8289$, and Anderson and Weber conjectured this to be best possible among all strategies. We disprove this conjecture.
\end{abstract}

\section{Introduction}

The area of rendezvous search studies how individuals can meet quickly in a physical or virtual space without a common description of the space and without prior coordination.
One of the canonical problems in the area is the rendezvous problem on discrete locations, which was first studied by \citet{AW90}. There are two players and $n$ locations. Each player visits one of the locations at each discrete time step $t=0,1,\dots$. The objective is to minimize the meeting time, \ie the first time at which the players visit the same location. In the asymmetric version of the problem, which allows distinct strategies for the two players, it is possible for one player to wait in a fixed location while the other tours the locations in a uniform random order. This ``wait for mommy'' strategy has an expected meeting time of $n/2$, which is optimal.

In the symmetric version of the problem, where both players must follow the same (randomized) strategy, \citeauthor{AW90} proposed to emulate the optimal asymmetric strategy in the following way: at time $t=0$, choose a home location uniformly at random; then, for each round of $n-1$ time steps, stay in the home location for the entire round with probability $\omega$, and with the remaining probability visit the $n-1$ non-home locations in a uniform random order. With an optimal choice of $\omega$, which depends on $n$, the strategy is now known as the Anderson--Weber strategy.

The Anderson--Weber strategy is easily seen to be optimal for $n=2$, where it is equivalent to visiting a random location in each time step~\citep{AW90}. Its optimality for $n=3$ was claimed by \citeauthor{AW90} and ultimately proved by~\citet{Weber12}. The difficult proof applies semidefinite duality to a relaxed problem to establish a lower bound matching the expected meeting time of the Anderson--Weber strategy. The proof strategy breaks down for $n=4$, and evidence had been available early on that optimality may break down as well~\citep{Weber09}. Indeed, an improvement over the Anderson--Weber strategy has now been obtained for any finite~$n\geq 4$~\citep{Cembrano26}. The improving strategy considers a group of three consecutive moving rounds and introduces intricate correlation among the orders in which locations are visited in those rounds. 

A conjecture of \citeauthor{AW90} that has been left open by the recent improvement concerns the limit as $n$ grows. Here, the optimal choice of $\omega\approx 0.2475$ leads to a meeting time of $cn + o(n)$ for $c\approx 0.8289$, and \citeauthor{AW90} conjectured that this constant is optimal among all rendezvous strategies. The conjecture has remained untouched and, at least until the recent improvement for all finite~$n$, largely unchallenged. 

In light of the improvement there now appear to be two plausible scenarios: either it is possible to carry an improvement from finite $n$ to the limit, or there is a reason why any such improvement must disappear. In the first scenario, the improvement for finite~$n$ would take the role of a stepping stone. The particular improvement shown by \citeauthor{Cembrano26} vanishes as $n$ grows, but the way in which correlations are introduced forms part of a wider family of round-based strategies that attempt to solve a related rendezvous problem on a graph. The wider family is poorly understood but carries the promise that a better understanding may bring an improvement. The second scenario is plausible because some of the intricacies that govern the case with finite~$n$ simply disappear in the limit. Indeed, a significant challenge in comparing the Anderson--Weber strategy and its competitors is the special role played by the home location. On the one hand, the home locations enable rounds of length $n-1$, which are difficult and perhaps impossible to beat by rounds of length~$n$. On the other hand, their existence means that moving rounds are not permutations of the set of locations but permutations of sets that differ by one element. In the limit the special treatment of the home location, or any other modification that adds or removes a constant number of steps per round, has no effect on the normalized expected meeting time. 

We will see that the eventual answer lies somewhere between the two scenarios: an improvement by similar means as that for finite~$n$ is doomed, but understanding why it fails reveals an improving strategy. A characteristic common to both the Anderson--Weber strategy and the family containing the improving strategy for finite~$n$ is that they are round-based, in the sense that they visit all locations whenever they decide to move. While we will not show it here, it can be shown that the Anderson--Weber strategy is optimal among round-based strategies as~$n$ tends to infinity. Any improvement in the limit must therefore come from a strategy that is not round-based. We will give such a strategy and show that it has a smaller expected meeting time in the limit than the Anderson--Weber strategy.

\subsection{Setting and Result}
\label{sec:setting}

Let $n\geq 2$. Let each player privately label the locations by elements of $[n]=\{1,\ldots,n\}$, such that label $1$ is the player's location at time~$0$ and the two labelings are related by a uniformly random bijection $\pi\colon[n]\to[n]$ with $\pi(1)\neq 1$.\footnote{Conditioning on distinct initial locations means that players cannot meet at time~$0$. If the initial locations were instead drawn independently and uniformly at random, the players would meet at time zero with probability $1/n$ and continue according to their strategy with the remaining probability. The expected meeting time would thus be multiplied by $1-1/n$, without changing its limiting value after
division by $n$.} 
A \emph{strategy} $\sigma$ is a probability distribution over sequences $(X_t)_{t\ge0}$ of private labels with $X_0=1$. The \emph{meeting time} $T_n$ of a strategy $\sigma$ is
\[
 T_n(\sigma)=\inf\{t\ge1:X_t=\pi(Y_t)\},
\]
where $(X_t)_{t\geq 0}$ and $(Y_t)_{t\geq 0}$ are independent random variables drawn according to $\sigma$.
Let 
\[
    R_n = \inf_\sigma \E[T_n(\sigma)],
\]
where the expectation is taken over the bijection $\pi$ and any randomness of $\sigma$.
The \emph{Anderson--Weber strategy} with parameter $\omega\in[0,1]$ is the strategy $\sigma$ such that, if $(X_t)_{t\geq 0}\sim \sigma$, then for all $k\geq 0$, $\bigl(X_{k(n-1)+1},X_{k(n-1)+2},\dots,X_{(k+1)(n-1)}\bigr)$ is equal to $(1,\dots,1)$ with probability $\omega$ and equal to a uniformly random permutation of $[n]\setminus\{1\}$ with probability $1-\omega$, independently of other rounds. \citet{AW90} claim that as $n\to\infty$, the optimal choice of the waiting probability $\omega=\theta$ leads to an expected meeting time of $cn+o(n)$ where 
\begin{equation}\label{eq:constants}
c=\frac{e^{-1}+\sqrt{(1-e^{-1})(3-e^{-1})}}2,\qquad
 \theta=\frac{c-1/2}{c+1/2}.
\end{equation}
\citeauthor{AW90} move to the limit before optimizing over $\omega$, but we will show as \Cref{lem:aw} below that the claim remains true if we allow choices of $\omega$ that depend on~$n$.

\citeauthor{AW90} conjectured that their strategy is optimal among all strategies, \ie that $\lim_{n\to\infty}R_n/n=c$. We disprove this conjecture.
\begin{theorem}\label{thm:main}
There exists a family of symmetric strategies with smaller expected meeting time than the Anderson--Weber strategy in the limit $n\to\infty$, \ie 
$\limsup_{n\to\infty}R_n/n<\caw$.
\end{theorem}

\subsection{Related Work}
\label{sec:related}

The rendezvous problem on discrete locations was first stated formally by Alpern~\citep[cf.][]{Alpern02} and first studied by \citet{AW90}. An optimal strategy is known only for the case where $n=2$, which is straightforward, and the case where $n=3$~\citep{Weber12}. The Anderson--Weber strategy is optimal in both of these cases, but is not optimal for any finite $n\geq 4$~\citep{Weber09,Cembrano26}. In the absence of an optimal strategy only loose lower bounds are known: $R_n\geq n/2+n/2^{36}$ for all $n$~\citep{BPSW23a} and $\liminf_{n \to \infty}R_n/n\geq 0.6389$~\citep{DHMR16}.

\section{Improvement Over the Anderson--Weber Strategy}
\label{sec:improvement}

For each $n\ge2$ and $\delta\in[0,1)$, we define a strategy $\SSS_\delta$ as follows.
Recall that, for each player, we assign label $1$ to the location that player occupies at time~$0$.
Similar to Anderson--Weber, our strategy proceeds in rounds of~$n-1$ time steps, with the exception of the first two rounds which are subdivided into two phases each. 
To define these phases, let $\delta\in [0,1)$.
Each player chooses a uniform subset~$A$ of~$\lfloor\delta (n-1)\rfloor$ labels in $[n] \setminus \{1\}$ independently of the other player. Let~$B$ be the remaining $n-1-\lfloor\delta (n-1)\rfloor$ labels in $[n] \setminus \{1\}$.
The first $2(n-1)$ time steps of our strategy are partitioned into four phases of respective lengths
\[
 n-1-\lfloor\delta (n-1)\rfloor,\quad \lfloor\delta (n-1)\rfloor,\quad \lfloor\delta (n-1)\rfloor,\quad n-1-\lfloor\delta (n-1)\rfloor.
\]

In the Anderson--Weber strategy, each player chooses two independent roles for the first two rounds, each \textit{wait} ($\mathrm{W}$) with probability~$\theta$ and \textit{move} ($\mathrm{M}$) with probability $1-\theta$.
Waiting means staying at the home location for the entire round, and moving means touring all non-home locations.
We keep this general framework, but depart from its strategy in the first two rounds in two aspects.
First, we introduce a certain correlation in the orders in which the locations are toured.
A player touring in the first round will first tour the locations in their set $B$ in the first phase, and then the locations in their set $A$ in the second phase. A player touring in the second round will first tour the locations in their set $A$ in the third phase and then tour the locations in their set $B$ in the fourth phase.
Second, we introduce a new strategy to the probability mix.
Conditional on choosing
$\WM$, phases 2 and 3 are interchanged with probability $1/3$. This gives rise to the exceptional
opening $F$, which moves the short $A$ tour from the beginning of
round two to the end of round one, and moves an equally long waiting phase in
the opposite direction.
Each player's partition is independent of her opening choice.
Conditional on the partitions and openings, every tour uses an independent uniform order of the corresponding set.
Moving to home or to the first location of a tour uses the first step of that phase.
The described opening corresponds to independently choosing a row of \Cref{tab:strategy}.
\begin{table}[t]
\centering
\begin{tabular}{@{}lccccc@{}}
\toprule
phase & 1 & 2 & 3 & 4 & \multirow{2}{*}{probability} \\
normalized duration & $1-\frac{\lfloor\delta (n-1)\rfloor}{n-1}$ & $\frac{\lfloor\delta (n-1)\rfloor}{n-1}$ & $\frac{\lfloor\delta (n-1)\rfloor}{n-1}$ & $1-\frac{\lfloor\delta (n-1)\rfloor}{n-1}$ & \\
\midrule
$\WW$ & $\hh$ & $\hh$ & $\hh$ & $\hh$ & $\theta^2$\\
$\WM$ & $\hh$ & $\hh$ & $A$ & $B$ & $\frac 23 \theta (1-\theta)$\\
$\MW$ & $B$ & $A$ & $\hh$ & $\hh$ & $\theta (1-\theta)$\\
$\MM$ & $B$ & $A$ & $A$ & $B$ & $(1-\theta)^2$\\
\makebox[\widthof{$\MM$}]{$F$} & $\hh$ & $A$ & $\hh$ & $B$ & $\frac13 \theta (1-\theta)$\\
\bottomrule
\end{tabular}
\caption{Two-round opening using home location label~$1$ and partition $(A,B)$ of the non-home locations, both private to the player. Durations are divided by $n-1$.}
\label{tab:strategy}
\end{table}

We let $\OO=\{\WW,\WM,\MW,\MM\}$ denote the set of ordinary openings.
After the opening, both players follow the Anderson--Weber strategy with waiting probability $\theta$, their original
homes, and randomness independent of the opening. 

The partition order makes the exchange useful. Against a $\WM$
opening, the exceptional opening~$F$ can find the waiting opponent before
the end of round one. Against an $\MM$ opening, the opponent tours their
set~$B$ while the exceptional player waits in phase 1, and tours their set~$A$ while she waits in phase 3. Thus these two
waiting periods together allow a complete search for her home.
The main loss occurs against $\MW$: leaving home early sacrifices
some meetings during the opponent's first tour.
We will show that, at first order in $\delta$, the gain against $\WM$ exceeds the loss
against $\MW$ when the exchange is used with the displayed probabilities.
The other pairings have zero first-order change. 

\subsection{Limiting Tours and the Anderson--Weber Benchmark}
\label{sec:limits}

Throughout the limiting calculations, time will be measured in fractions of~$n-1$.
The normalized endpoints of the four phases converge to $\tau_0,\ldots,\tau_4$, where
\[
 \tau_0=0,\quad \tau_1=1-\delta,\quad \tau_2=1,\quad \tau_3=1+\delta,\quad
 \tau_4=2,
\]
and phase $i$ has limiting normalized length $\lambda_i=\tau_i-\tau_{i-1}$. 
For a pair of openings, let $M_1\in\{A,B\}$ be the part of the second player's partition that contains the first player's home, and $M_2\in\{A,B\}$ the part of the first player's partition that contains the second player's home. Given $(M_1,M_2)$, call
phase $i$ \emph{joint} if both players tour, \emph{finding} if one player
waits and the other tours a set containing her home, and \emph{idle}
otherwise. For openings $U,V\in \OO\cup \{F\}$, home-membership configuration $(M_1,M_2)=m\in \{A,B\}^2$, $i\in[4]$, and $t\in[0,\lambda_i]$, let
\[
 \rho_i(t;U,V,m)=
 \begin{cases}
  e^{-t} & \text{if phase $i$ is joint},\\
  1-t/\lambda_i & \text{if phase $i$ is finding},\\
  1 & \text{if phase $i$ is idle.}
 \end{cases}
\]
Finally, let $S_n(t;U,V,m)$ be the probability, conditional on openings $U,V\in \OO\cup \{F\}$ and home-membership configuration $(M_1,M_2)=m\in \{A,B\}^2$, that the players do not meet during steps $1,\dots,\lfloor t(n-1)\rfloor$.

A simultaneous tour has exponential survival in the limit, while a tour
searching for a stationary home has a uniform hitting time, so that $\rho_i(t;U,V,m)$ corresponds to the limiting survival factor for the first $t$ units of phase $i$, for fixed openings and home memberships.
The following lemma combines these facts and supplies the only limit result needed in
the proof.
We note that it also applies to the first two rounds of the Anderson--Weber strategy if we set $\delta=0$.
In this case, zero-length phases are omitted, and their survival factor at time zero is defined to be one.
Moreover, the only possible home-membership configuration is $m=(B,B)$, and
statements conditional on $m$ refer only to this configuration.

\begin{lemma}
\label{lem:tours}
Fix $\delta\in[0,1)$ and a pair of openings $U,V\in \OO\cup \{F\}$. Then
$M_1$ and $M_2$ are independent with $\PP[M_1=A]\to\delta$. Moreover, conditional on $(M_1,M_2)=m\in \{A,B\}^2$, $S_n(\cdot;U,V,m)\to S(\cdot;U,V,m)$ uniformly on $[0,2]$, where $S(0;U,V,m)=1$ and
\[
 S(\tau_{i-1}+t;U,V,m)=S(\tau_{i-1};U,V,m)\,\rho_i(t;U,V,m)
 \qquad\text{for } 0\le t\le\lambda_i.
\]
\end{lemma}
\begin{proof}
We first consider two fixed sets of $h$ locations that intersect in $g$
locations, toured simultaneously in independent uniform orders. For each
common location $x$, let $E_x$ be the event that both tours visit $x$
at the same step among the first $j\leq h$ steps. The event of a meeting
during these steps is $\bigcup_x E_x$, so we seek
\[
 Q_{h,g}(j)=1-\PP\Bigl[\textstyle\bigcup_x E_x\Bigr].
\]
To apply inclusion--exclusion, fix $r$ distinct common locations
$x_1,\ldots,x_r$. For all events $E_{x_1},\ldots,E_{x_r}$ to occur,
these locations must occupy matching positions in the two tours,
all among the first $j$ steps. There are $(j)_r$ ways to assign
distinct positions to these $r$ locations, where
$(a)_r=a(a-1)\cdots(a-r+1)$ with $(a)_0=1$ denotes the falling factorial.
For any fixed assignment, a uniform tour places the locations
at the prescribed positions with probability
$(h-r)!/h!=1/(h)_r$. Independence of the two tours therefore gives
probability $1/(h)_r^2$ for that assignment in both tours.
Since different assignments are disjoint,
\[
 \PP[E_{x_1}\cap\cdots\cap E_{x_r}]
 =\frac{(j)_r}{(h)_r^2}.
\]
There are $\binom{g}{r}$ choices of the $r$ common locations.
Thus inclusion--exclusion gives
\[
 Q_{h,g}(j)
 =\sum_{r=0}^{\min(g,j)}
   (-1)^r\binom{g}{r}\frac{(j)_r}{(h)_r^2}
 =\sum_{r=0}^{\min(g,j)}
   (-1)^r\frac{(g)_r(j)_r}{r!\,(h)_r^2}.
\]

For each fixed $r$, the falling factorial $(x)_r$ is a polynomial
in $x$ with leading term $x^r$. Hence, uniformly over integers
$0\le x\le h$,
\[
 \frac{(x)_r}{h^r}
 =\left(\frac{x}{h}\right)^r+O_r(h^{-1}),
 \qquad
 \frac{(h)_r}{h^r}=1+O_r(h^{-1}),
\]
where the implied constants may depend on $r$. Consequently,
\[
 \frac{(g)_r(j)_r}{r!\,(h)_r^2}
 =\frac{(gj/h^2)^r}{r!}+O_r(h^{-1}),
\]
uniformly over $0\le g,j\le h$. Here and below, the
inclusion--exclusion summand is interpreted as zero when
$r>\min(g,j)$.

Moreover, we have $(g)_r,(j)_r\le(h)_r$ and hence, $\frac{(g)_r (j)_r}{r! (h)_r^2} \leq \frac{1}{r!}$ whenever $r\le\min(g,j)$, and $\frac{(gj/h^2)^r}{r!} \leq \frac{1}{r!}$.
We therefore obtain, for every fixed $R$,
\begin{align*}
 \varepsilon_h
 \coloneqq
 \max_{g,j\in\{0,\ldots,h\}}
 \left|Q_{h,g}(j)-e^{-gj/h^2}\right|
 &\le
 \sum_{r=0}^{R}
 \max_{g,j\in\{0,\ldots,h\}}
 \left|
 \frac{(g)_r(j)_r}{r!\,(h)_r^2}
 -\frac{(gj/h^2)^r}{r!}
 \right|
 +2\sum_{r>R}\frac1{r!}\\
 &\le O_R(h^{-1})+2\sum_{r>R}\frac1{r!},
\end{align*}
with the same convention for zero summands as above.
The finite sum tends to zero as $h\to\infty$, while the
tail is independent of $h$. Thus
$\limsup_{h\to\infty}\varepsilon_h
\le2\sum_{r>R}1/r!$ for every $R$, and letting $R\to\infty$
gives $\varepsilon_h\to0$.

We fix the openings $U, V$ and note that each player's partition is uniform and independent of the
other's. Moreover, $M_1$ and $M_2$ are independent, with
\(
 \PP[M_1=A]=\PP[M_2=A]
 =\frac{\lfloor\delta(n-1)\rfloor}{n-1}\longrightarrow\delta.
\)
We denote $M=(M_1,M_2)$ and fix $M=m$ for a configuration $m\in \{A,B\}^2$ with positive
limiting probability in what follows.
For compactness, we omit $U,V,m$ in the survival functions below.

Let $\mathcal P_n$ denote the pair of partitions in a canonical labeling. Conditional on $\mathcal P_n$,
let $F_{n,i}(j)$ be the probability of no meeting during
the first $j$ steps of phase $i$. The length $h_{n,i}$ of phase $i$ satisfies
$h_{n,i}/(n-1)\to\lambda_i$.
Fixing a time $t\in (\tau_{i-1},\tau_i)$ strictly inside a nonempty limiting phase and letting
\(
 j=\lfloor t(n-1)\rfloor-\sum_{\ell<i}h_{n,\ell},
\)
we have
$j/h_{n,i}\to(t-\tau_{i-1})/\lambda_i$.
Conditional on $\mathcal P_n$, different phases use independent tour orders, so
\[
 S_n(t)=
 \E\left[
   \left(\prod_{\ell<i}F_{n,\ell}(h_{n,\ell})\right)
   F_{n,i}(j)
   \,\middle|\,M=m
 \right],
\]
where omitted phases contribute a factor of one.
We show that every factor converges in probability,
conditional on $M=m$, to its prescribed deterministic limit.

If phase $i$ is idle, $F_{n,i}(j)=1$.
If it is finding, the waiting home has a uniform position
in the tour, even conditional on $\mathcal P_n$, so
\(
 F_{n,i}(j)=1-\frac{j}{h_{n,i}}
 \longrightarrow
 1-\frac{t-\tau_{i-1}}{\lambda_i}.
\)

Suppose phase $i$ is joint, and write $h=h_{n,i}$.
Both players tour sets of size $h$. If $G$ is their
overlap size, then $F_{n,i}(j)=Q_{h,G}(j)$.
To estimate $G$, remove the other player's home from
each toured set whenever it is present.
Conditional on $M=m$, the resulting sets are independent
uniform subsets of the $n-2$ nonhome locations, with
sizes $a,b\in\{h-1,h\}$ determined by $m$.
Conditional on either set, $G$ is therefore hypergeometric,
and
\[
 \E[G\mid M=m]=\frac{ab}{n-2}
              =\frac{h^2}{n-1}+O(1),
 \qquad
 \operatorname{Var}(G\mid M=m)\le n.
\]
Since $h/(n-1)\to\lambda_i>0$, Chebyshev's inequality gives
$G/h\to\lambda_i$ in probability. Consequently,
\[
 \frac{Gj}{h^2}
 =\frac Gh\frac jh
 \longrightarrow t-\tau_{i-1}
 \quad\text{in probability}.
\]
Together with
$|Q_{h,G}(j)-e^{-Gj/h^2}|\le\varepsilon_h\to0$,
this proves
$F_{n,i}(j)\to e^{-(t-\tau_{i-1})}$ in probability.
The argument also covers $\delta=0$, when every nonempty
joint phase has $h=n-1$ and $G=n-2$.

Applying the same calculations with $j=h_{n,\ell}$ shows
that each completed-phase factor converges to
$\rho_\ell(\lambda_\ell)$.
Thus the product inside the conditional expectation
converges in probability to
\[
 \left(\prod_{\ell<i}\rho_\ell(\lambda_\ell)\right)
 \rho_i(t-\tau_{i-1})=S(t).
\]
Since this product lies in $[0,1]$, its expectation
converges to the same limit. This proves pointwise
convergence at every interior time of a nonempty phase.
At $t=0$ both functions equal one; at $t=2$ the same
product argument applies with every phase completed.
At the remaining phase boundaries, pointwise convergence
follows by sandwiching $S_n$ between its values at nearby
interior times and using continuity of $S$.

Finally, this convergence is uniform on $[0,2]$.
Indeed, for any $\varepsilon>0$, continuity of $S$ gives
a finite sequence $0=t_0<\cdots<t_q=2$ such that $S$ varies
by at most $\varepsilon$ on each interval.
Monotonicity of $S_n$ and $S$ then yields
\[
 \sup_{0\le t\le2}|S_n(t)-S(t)|
 \le
 \max_{0\le k\le q}|S_n(t_k)-S(t_k)|+\varepsilon.
\]
The finite maximum tends to zero, and $\varepsilon$
is arbitrary.
\end{proof}

For $\omega\in[0,1)$, let $W_n(\omega)$ be the expected meeting time of the Anderson--Weber strategy with waiting probability $\omega$. Let $W_n=W_n(\theta)$. The following lemma establishes that the optimal waiting probability in the limit is $\theta$, resulting in a meeting time of $cn+o(n)$. 
\begin{lemma}\label{lem:aw}
For all $n\ge 3$, $W_n<\infty$. Moreover, $\lim_{n\to\infty}\inf_{\omega\in [0,1)}W_n(\omega)/n=\lim_{n\to\infty}W_n(\theta)/n=c$.
\end{lemma}
\begin{proof}
Consider the Anderson--Weber strategy with waiting probability $\omega\in[0,1)$. Let $a_n(\omega)$ be the expected meeting time truncated at the end of one round, divided by $n-1$, and let $b_n(\omega)$ be the probability that no meeting occurs in that
round. Then $W_n(\omega)=(n-1)a_n(\omega)+b_n(\omega)W_n(\omega)$, and thus $W_n(\omega)=(n-1)\,a_n(\omega)/(1-b_n(\omega))$ whenever $b_n(\omega)<1$.

A round in the Anderson--Weber strategy can be viewed as a single 
phase with $\lambda_1=1$, and since each tour visits all non-home locations, 
this phase is joint if both players tour, finding if one player 
tours and one player waits, and idle if both players wait. 
The limiting normalized truncated cost $\int_0^1S(t;U,V,m)\dd t$ and 
the limiting failure probability $S(1;U,V,m)$ for each of these 
cases are thus given by \Cref{lem:tours} with $\delta=0$. If both 
players tour, which happens with probability $(1-\omega)^2$, $
\int_0^1S(t;U,V,m)\dd t=1-e^{-1}$ and $S(1;U,V,m)=e^{-1}$. If one 
player tours and one player waits, which happens with probability 
$2\omega(1-\omega)$, $\int_0^1S(t;U,V,m)\dd t=1/2$ and 
$S(1;U,V,m)=0$. If both players wait, which happens with probability 
$\omega^2$, $\int_0^1S(t;U,V,m)\dd t=1$ and $S(1;U,V,m)=1$. It 
follows that $a_n(\omega)\to a(\omega)$ and 
$b_n(\omega)\to b(\omega)$ uniformly in $\omega$, where
\begin{equation*}
 a(\omega)=\omega+(1-e^{-1})(1-\omega)^2,
 \qquad b(\omega)=\omega^2+e^{-1}(1-\omega)^2.
\end{equation*}
Since $b(\omega)<1$, the limiting normalized expected meeting time is
$a(\omega)/(1-b(\omega))$.

We now minimize the limiting expected meeting time over $\omega$.
The constant $c$ given in \Cref{eq:constants} is the unique
positive root of the polynomial
\[
 x^2-e^{-1}x+e^{-1}-\frac{3}{4}.
\]
This polynomial is negative at $x=1/2$ and positive at $x=1$,
so $c\in(1/2,1)$ and $\theta=(c-1/2)/(c+1/2)\in (0,1)$.
Since $c^2=e^{-1}c-e^{-1}+3/4$,
\begin{align*}
 a(\omega)-c(1-b(\omega))
 &=\bigl[1-e^{-1}+c(1+e^{-1})\bigr]\omega^2
   +\bigl[2e^{-1}(1-c)-1\bigr]\omega
   +(1-c)(1-e^{-1}) \notag\\
 &=\left(c^2+c+\frac14\right)\omega^2
   -2\left(c^2-\frac14\right)\omega
   +c^2-c+\frac14 \notag\\
 &=\bigl((c+\tfrac12)\omega-(c-\tfrac12)\bigr)^2.
\end{align*}
Since $1-b(\omega)>0$, we can divide by this expression to obtain
\[
 \frac{a(\omega)}{1-b(\omega)}
 =c+
 \frac{\bigl[(c+\tfrac12)\omega-(c-\tfrac12)\bigr]^2}
      {1-b(\omega)}
 \ge c,
\]
with equality precisely when $\omega=\theta$. Thus $c$ is
the optimal limiting value, and $\theta$ the unique
minimizer. For waiting probability $\theta$, one player tours and one player waits with probability $2\theta(1-\theta)>0$, and this  guarantees a meeting. Thus $W_n<\infty$ for every $n\ge2$,
and the convergence result established above yields $W_n/n\to c$.

We finally check that a waiting probability that
depend on $n$ cannot produce a smaller limiting value.
The only possible difficulty is near $\omega=1$, where
the denominator $1-b(\omega)$ tends to zero.
If both players wait, the round lasts $n-1$ steps without
a meeting. It follows that $a_n(\omega)\ge \omega^2$ and $b_n(\omega)\ge\omega^2$, and thus
\[
 \frac{W_n(\omega)}n
 =\frac{n-1}{n}\cdot \frac{a_n(\omega)}{1-b_n(\omega)}
 \ge\frac{n-1}{n}\cdot \frac{\omega^2}{1-\omega^2}.
\]
This lower bound diverges as $\omega\to 1$, uniformly for
$n\ge2$. Since the fixed choice $\omega=\theta$ has a normalized
expected meeting time tending to $c$, waiting probabilities 
sufficiently close to $1$ cannot be optimal for large $n$. It 
thus suffices to optimize over $[0,1-\varepsilon]$ for
some fixed $\varepsilon>0$, chosen so that this interval
contains $\theta$. On this interval $1-b(\omega)$ is bounded
away from zero, so the uniform convergence of $a_n$ and $b_n$
implies uniform convergence of their ratio. The minimum
normalized expected time for finite~$n$ thus converges to
the minimum of $a(\omega)/(1-b(\omega))$, which is equal to $c$.
\end{proof}

\subsection{Opening Cost}
\label{sec:pair-costs}

We will now use the survival function from the previous section to obtain the survival probability conditional only on the openings $U,V\in\OO\cup\{F\}$. To this end, we will average over the limiting distribution of the home-membership configuration $(M_1,M_2)$.
Let $p_\delta(A)=\delta$, $p_\delta(B)=1-\delta$, and
\[
 \overline S_\delta(t;U,V)
 =\sum\nolimits_{m_1,m_2\in\{A,B\}}
   p_\delta(m_1)p_\delta(m_2)
   S(t;U,V,(m_1,m_2)).
\]
Let $A_\delta(U,V)$ be the limiting normalized expected time spent in the opening, \ie the limit of the expected meeting time truncated at $2(n-1)$ and divided by $n-1$, and let $B_\delta(U,V)$ be the limiting probability that the opening is completed without a meeting. Then, by \Cref{lem:tours},
\[
 A_\delta(U,V)=\int_0^2\overline S_\delta(t;U,V)\dd t,
 \qquad
 B_\delta(U,V)=\overline S_\delta(2;U,V).
\]
Let 
\[
 C_\delta(U,V)=A_\delta(U,V)+cB_\delta(U,V)
\]
be the limiting normalized expected meeting time of a pair of strategies that open with $U$ and $V$ and continue with the Anderson--Weber strategy if the opening is unsuccessful. 
The following lemma shows that conditional on both openings being ordinary, this meeting time does not depend on $\delta$.
\begin{lemma}\label{lem:ordinary}
For $U,V\in\OO$, $C_\delta(U,V)$ is independent of $\delta$.
\end{lemma}
\begin{proof}
Fix $U,V\in\OO$. By definition,
\[
 C_\delta(U,V)=\sum\nolimits_{m_1,m_2\in\{A,B\}}p_\delta(m_1)p_\delta(m_2)
 \Bigl(\int_0^2S(t;U,V,(m_1,m_2))\dd t+c\,S(2;U,V,(m_1,m_2))\Bigr),
\]
We will split the integral into the two rounds $[0,1]$ and
$[1,2]$ and compute the contribution of each round.

Consider a particular round, and let $s$ be the survival probability at the start of this round. Since $U,V\in\OO$, a player either waits or tours for the entire duration of the round, and a touring player visits all non-home locations. If both players tour or both players wait, the outcome does not depend on the value of~$m$. Indeed, if both players tour, both phases of a round are joint, so by \Cref{lem:tours} the round contributes $s(1-e^{-1})$ to the integral and ends with survival probability $se^{-1}$. If both players wait, both phases of the round are idle, so the round contributes $s$ to the integral and ends with survival probability $s$. 

Now consider the first round, if any, in which the roles differ. All subsequent contributions vanish, since a meeting is guaranteed by the end of this round.
Let $\lambda$ be the length of its first phase, and observe that one of its phases is finding and the other is idle. By \Cref{lem:tours}, if the first phase is finding, which happens with probability $\lambda$, the round contributes $s\lambda/2$; if the first phase is idle and the second phase is finding, which happens with probability $1-\lambda$, the round contributes $s(\lambda+(1-\lambda)/2)$. In any previous round both players waited or both players toured, so $s$ does not depend on $m$, and the round contributes
\[
 s\biggl(\lambda\cdot\frac\lambda2+(1-\lambda)\Bigl(\lambda+\frac{1-\lambda}2\Bigr)\biggr)=\frac{s}{2}
\]
and ends with survival probability~$0$.

Thus, after averaging over the home memberships, each round has normalized cost and survival factors independent of $\delta$. 
Before the first round with
different roles, survival is independent of the home memberships; after that round it is zero.
Consequently, both the expected truncated cost $A_\delta(U,V)$ and the terminal survival probability $B_\delta(U,V)$ are independent of $\delta$.
The same therefore holds for
$C_\delta(U,V)=A_\delta(U,V)+cB_\delta(U,V)$.
\end{proof}

For the exceptional opening, only two opponents contribute to the first
derivative. Against $\WM$, the early $A$ tour creates an opportunity to
meet while the opponent is still waiting. Against $\MW$, the exceptional
player's early departure costs some first-round meetings. The next lemma
calculates both effects and verifies that the other first derivatives
vanish.

\begin{lemma}
\label{lem:exceptional}
Let $k=(1-c)e^{-1}$. For every $\delta\in[0,1)$,
\begin{align*}
C_\delta(F,\WW) &= \tfrac32-\delta^2,\\
C_\delta(F,\WM) &= 2-\delta-\delta^2+\tfrac{\delta^3}{2}-k(1-\delta)^2e^{\delta},\\
C_\delta(F,\MW) &= \tfrac12+\delta-\tfrac{\delta^2}{2}
      +e^{-\delta}\Bigl(c\delta^2-\tfrac{\delta(1-\delta)^2}{2}\Bigr),\\
C_\delta(F,\MM) &= \tfrac12+\delta-\tfrac{\delta^2}{2}
      -\delta\bigl(1-\tfrac{\delta}{2}\bigr)e^{-\delta},\\
C_\delta(F,F) &= 2-k-\delta\bigl(1-e^{-\delta}\bigr).
\end{align*}
Moreover, the right derivatives are
\(
  \partial_\delta C_\delta(F,\WM)\big|_{0}=-1+k,\
  \partial_\delta C_\delta(F,\MW)\big|_{0}=\tfrac12,
\)
and the right derivatives of the other three expressions vanish at zero.
\end{lemma}
\begin{proof}
Assume that the first player uses $F$. 
For each opening of the second player, we consider the possible phase types depending on $(M_1,M_2)$, where $\PP[M_i=A]=\delta$
and $\PP[M_i=B]=1-\delta$ independently. 
Within each configuration, every phase contribution is multiplied by the probability of surviving the preceding phases.
A finding phase guarantees a meeting by its end, so
later phases and the continuation according to the Anderson--Weber strategy contribute zero.

Against $\WW$, phases 1 and 3 are idle. Phase 2 is finding if $M_2=A$, and
otherwise phase 4 is finding. Hence
\[
 C_\delta(F,\WW)=\delta\bigl(1-\delta+\tfrac\delta2\bigr)
 +(1-\delta)\bigl(1-\delta+2\delta+\tfrac {1-\delta}2\bigr).
\]
Against $\WM$, phase 1 is idle, phase 2 is finding if $M_2=A$, phase 3 is
finding if $M_1=A$, and otherwise phase 4 is joint. Hence
\[
 C_\delta(F,\WM)=\delta\bigl(1-\delta+\tfrac\delta2\bigr)
 +(1-\delta)\delta\bigl(1-\delta+\tfrac{3\delta}2\bigr)
 +(1-\delta)^2\bigl(1-\delta+2\delta+1-e^{-(1-\delta)}+ce^{-(1-\delta)}\bigr).
\]
Against $\MW$, phase 1 is finding if $M_1=B$. Otherwise phase 2 is joint
and phase 3 is idle, and phase 4 is finding if $M_2=B$ and idle otherwise.
Hence
\[
 C_\delta(F,\MW)=\tfrac{(1-\delta)^2}2
 +\delta\Bigl(1-\delta+1-e^{-\delta}+e^{-\delta}\Bigl(\delta+\tfrac{(1-\delta)^2}{2}+\delta(1-\delta+c)\Bigr)\Bigr).
\]
Against $\MM$, phase 1 is finding if $M_1=B$. Otherwise phase 2 is joint
and phase 3 is finding. Hence
\[
 C_\delta(F,\MM)=\tfrac{(1-\delta)^2}2+\delta\bigl(1-\delta+1-e^{-\delta}+\tfrac{e^{-\delta}\delta}2\bigr).
\]
Against $F$, the phases are idle, joint, idle, and joint for every $M$.
Hence
\[
 C_\delta(F,F)=1-\delta+(1-e^{-\delta})+e^{-\delta}\bigl(\delta+1-e^{-(1-\delta)}+ce^{-(1-\delta)}\bigr).
\]
Using $k=(1-c)e^{-1}$, these simplify to the stated
expressions, and differentiating at zero
gives the stated derivatives.
\end{proof}

\subsection{Proof of \texorpdfstring{\Cref{thm:main}}{Theorem 1}}

Let $w_U$ be the probability of each opening $U\in \OO\cup\{F\}$ of $\SSS_\delta$, and set
\begin{equation*}
 Z(\delta)=\sum_{U,V\in\OO\cup\{F\}}w_Uw_VC_\delta(U,V),\qquad \delta\in [0,1).
\end{equation*}
We first show that $Z(\delta)$ is the limiting normalized expected meeting time of $\SSS_\delta$.
Let $A_{\delta,n}$ be the unnormalized expected time truncated at the
end of the opening, and let $B_{\delta,n}$ be its failure probability.
After a failed opening, continuation according to the Anderson--Weber strategy has an expected cost
of $W_n$, even when conditioned on the entire previous history. 
Therefore
\begin{equation}
\label{eq:finite-mean}
\E[T_n(\SSS_\delta)]=A_{\delta,n}+B_{\delta,n} W_n<\infty.
\end{equation}
By \Cref{lem:tours} and the definition of $A_\delta$ and $B_\delta$,
$A_{\delta,n}/n$ and $B_{\delta,n}$ converge to the corresponding
$w$-weighted sums of $A_\delta(U,V)$ and $B_\delta(U,V)$, and
\Cref{lem:aw} gives $W_n/n\to c$. Dividing \Cref{eq:finite-mean} by
$n$ therefore gives $\lim_{n\to\infty}\frac{\E[T_n(\SSS_\delta)]}n=Z(\delta)$.

When $\delta=0$, the short
phases vanish, $F$ coincides with $\WM$, and their
combined probability is $\theta(1-\theta)$.
Hence \Cref{lem:aw} gives $Z(0)=c$.
By \Cref{lem:ordinary,lem:exceptional}, the only nonzero contributions to the right derivative of $Z$ at zero come from pairings of $F$ with $\WM$ or $\MW$. 
By \Cref{lem:exceptional} and symmetry,
\begin{align*}
 Z'(0)
 &=2\frac{\theta (1-\theta)}{3}
   \left[\frac{2\theta (1-\theta)}{3}(-1+(1-c)e^{-1})+\theta (1-\theta)\frac12\right]=\frac{\theta^2(1-\theta)^2}{9}(4(1-c)e^{-1}-1) \eqcolon \kappa.
\end{align*}
Since $c>1/2$ and $e^{-1}<1/2$, we have
$(1-c)e^{-1}<1/4$. Thus $\kappa<0$, and Taylor's formula yields
\[
 Z(\delta)=c+\kappa\delta+O(\delta^2)
 \quad\text{as }\delta\downarrow0.
\]
Choose any sufficiently small fixed $\delta>0$ with $Z(\delta)<c$.
For every $n$, $R_n\le\E[T_n(\SSS_\delta)]$, so
\[
 \limsup_{n\to\infty}\frac{R_n}{n}\le Z(\delta)<c.
\]

\paragraph{Acknowledgments}
Large language models Claude and ChatGPT were used as tools in the discovery of the result and the production of the writeup. Full responsibility for the work lies with the authors.

\bibliographystyle{plainnat}
\bibliography{bibliography}

\end{document}